\documentclass[11pt,a4paper]{article}
\usepackage[margin=28mm]{geometry}
\usepackage{amsmath,amssymb,amsthm}
\usepackage[colorlinks=true,linkcolor=blue,citecolor=blue,urlcolor=blue]{hyperref}
\hypersetup{pdftitle={A cutoff argument for the nonexistence of fully localized three-dimensional gravity waves},pdfsubject={Working draft of a conditional nonexistence argument}}
\usepackage{enumitem}
\setlist{itemsep=3pt,topsep=5pt}
\allowdisplaybreaks[2]
\numberwithin{equation}{section}
\newtheorem{proposition}{Proposition}
\newtheorem{lemma}[proposition]{Lemma}
\newtheorem{theorem}{Theorem}
\theoremstyle{remark}

\newcommand{\R}{\mathbb R}
\newcommand{\Om}{{\Omega}}
\newcommand{\bfT}{{\bf T}}
\newcommand{\bfU}{{\bf U}}
\newcommand{\bfV}{{\bf V}}
\newcommand{\bfN}{{\bf N}}
\newcommand{\bfn}{{\bf n}}
\newcommand{\bfe}{{\bf e}}

\newcommand{\dd}{\,\mathrm d}
\newcommand{\RR}{\mathbb{R}}
\newcommand{\dxi}{\dd\xi}
\newcommand{\N}{\boldsymbol{N}}
\newcommand{\dV}{\dd V}
\newcommand{\grad}{\nabla}
\newcommand{\diver}{\operatorname{div}}
\newcommand{\supp}{\operatorname{supp}}
\newcommand{\norm}[1]{\left\lVert#1\right\rVert}
\newcommand{\abs}[1]{\left\lvert#1\right\rvert}
\title{Nonexistence of fully localized three-dimensional
solitary gravity waves}
\author{Evgeniy Lokharu\thanks{Centre for Mathematical Sciences, Lund University,
  Box~118, SE-221~00 Lund, Sweden.\newline
  \href{mailto:evgeniy.lokharu@math.lu.se}{\nolinkurl{evgeniy.lokharu@math.lu.se}}}
  \ and Dag Nilsson\thanks{Department of Mathematics and Physics, Linnaeus University,
  SE-351~95 V{\"a}xj{\"o}, Sweden.\newline
  \href{mailto:dag.nilsson@lnu.se}{\nolinkurl{dag.nilsson@lnu.se}}}}
\date{11 November 2026}

\begin{document}
\maketitle

\begin{abstract}
We consider the classical open question of the nonexistence of fully localized three-dimensional gravity solitary waves. Under explicit regularity assumptions, we establish a new anisotropic integral identity that, combined with the kinetic energy identity, prevents the formation of pure gravity solitary waves, both in finite and infinite depth. For the gravity-capillary problem, the identity excludes radial profiles and profiles invariant under interchanging the longitudinal and transverse coordinates.
\end{abstract}

\section{Introduction}

In this paper, we investigate the nonexistence of fully localized solitary waves, i.e., traveling wave solutions of the three-dimensional water-wave problem that decay in all horizontal directions. Long-wave theory gives one reason to expect an obstruction to the existence of such waves. In finite depth, small-amplitude gravity waves with slow transverse variation lead to the
Kadomtsev--Petviashvili-II (KP-II) equation. de Bouard and Saut~\cite{deBouardSaut1997} used Pohozaev-type identities to prove the nonexistence of solitary waves for the KP-II equation.
An argument for the full water wave problem must also account for waves outside
this asymptotic regime. Craig~\cite{Craig2002} used the maximum principle and the free-surface Bernoulli condition to exclude sufficiently localized three-dimensional gravity waves of one sign. The paper explicitly raised the remaining possibility of a profile with both elevation and depression. Such a profile could approach the undisturbed level in every direction while crossing it within the wave.
There are restrictions on this possibility from both the evolution equations
and the steady problem. For smooth, localized initial data that are small in the norms specified in the respective theorems, the dispersive estimates of Germain, Masmoudi and Shatah in infinite depth~\cite{GermainMasmoudiShatah2012} and of Wang over a flat bed~\cite{Wang2019} preclude a nonzero profile of permanent form. The amplitude of a translating wave is constant in time,
whereas the dispersive estimates force it to decay. For pure gravity waves
in two-dimensional deep water, Hur~\cite{Hur2012} obtained nonexistence of solitary waves under an algebraic decay assumption, and Ifrim and
Tataru~\cite{IfrimTataru2020} subsequently established nonexistence at low
regularity. For steady waves in higher dimensions, Hur~\cite{Hur2015} derived a Pohozaev identity relating the kinetic, gravitational, and surface energies. With positive gravity and zero surface tension, this identity is compatible with positive kinetic energy and therefore does not, by itself, rule out nontrivial waves. Wheeler~\cite{Wheeler2018}
proved that, under algebraic decay hypotheses in deep water, the velocity
potential has a dipole far field and the excess mass
$\int_{\mathbb R^2}\eta$ vanishes in three dimensions. The latter
condition requires any nonzero surface profile in that class to have both
signs. 

In this paper, we consider an inviscid, incompressible, irrotational fluid with a free
surface given by a graph. Without any smallness or sign assumptions on the surface profile, we show that, under mild regularity assumptions, no nontrivial pure gravity traveling solutions with $\eta \in H^1 \cap W^{1,\infty}$ can exist in either finite or infinite depth. The main ingredient of the proof is a new anisotropic integral identity (see Proposition \ref{proposition_id2}).

Surface tension changes the non-existence conclusion because the same horizontal
deformation changes the area of the free surface. Fully localized
gravity--capillary waves have been constructed in finite depth for strong
surface tension by Groves and Sun~\cite{GrovesSun2008} and for weak surface
tension by Buffoni, Groves and Wahl\'en~\cite{BuffoniGrovesWahlen2018}.
The respective regimes correspond to Bond numbers above and below $1/3$,
with positive surface tension in both cases.
In infinite depth, Buffoni, Groves and Wahl\'en~\cite{BuffoniGrovesWahlen2022}
constructed waves whose profiles are even in each horizontal coordinate.
When the dynamic boundary condition includes the usual curvature term
with surface tension coefficient $\sigma>0$, we obtain
\[
  \int_\Omega \bigl(2\phi_y^2+\phi_z^2\bigr)\,dV
   =\sigma\int_{\mathbb R^2}
    \frac{\eta_x^2-\eta_y^2}{\sqrt{1+|\nabla\eta|^2}}\,dx\,dy .
\]
For every nontrivial, fully localized gravity–capillary solitary wave satisfying our regularity assumptions, the \(\eta_x^2\) term contributes more to the integral on the right than the \(\eta_y^2\) term. The two contributions are equal for radial profiles and, more generally, for profiles invariant under interchanging \(x\) and \(y\), so such profiles are excluded.


\section{Formulation of the problem and main results}

Let $\xi=(x,y)\in\R^2$, with $x$ the direction of propagation and $y$ the
transverse direction. The vertical coordinate is $z$. Fix $g,h>0$ and a wave
speed $c\in\R$. The fluid domain and free surface are
\[
 \Om=\{(\xi,z):-h<z<\eta(\xi)\},\qquad
 S=\{(\xi,\eta(\xi)):\xi\in\R^2\}.
\]
The flat bottom boundary will be denoted by $B$. Let $\phi$ be the velocity potential. In the moving reference frame, the governing equations are
\begin{align}
 \Delta\phi&=0 &&\text{in }\Om,\label{eq:laplace}\\
 \phi_z&=0 &&\text{on }z=-h,\label{eq:bottom}\\
 \phi_z-\phi_x\eta_x-\phi_y\eta_y&=-c\eta_x
       &&\text{on }S,\label{eq:kinematic}\\
 \frac12\abs{\grad\phi}^2-c\phi_x+g\eta - \sigma \diver \left(\frac{\nabla \eta}{\sqrt{1 + |\nabla \eta|^2}}\right)&=0
       &&\text{on }S.\label{eq:bernoulli}
\end{align}
The Bernoulli constant is normalized to zero, as appropriate for an undisturbed fluid at infinity. These are the classical irrotational equations; see, for example,\ \cite{Craig2002}.

Our main result can now be stated as follows.

\begin{theorem}\label{prop:main}
Let $\sigma\geq0$ be given. Suppose $\eta\in C^2(\R^2)$ and $\phi\in C^2(\overline\Om)$ are real-valued
classical solutions of \eqref{eq:laplace}--\eqref{eq:bernoulli}. Assume
\begin{align}
 &\eta\in H^1(\R^2)\cap W^{1,\infty}(\R^2),
       \qquad h+\eta\ge d_0>0,\label{eq:surface-hyp}\\
 &\phi\in L^\infty(\Om).
       \label{eq:potential-hyp}
\end{align}
Then 
\[
    \int_{\Om}(2\phi_y^2+\phi_z^2)\dV
    =\sigma\int_{\R^2}\frac{\eta_x^2-\eta_y^2}{\sqrt{1+|\nabla\eta|^2}}\dxi.
\]
For $\sigma=0$, we conclude $\grad\phi\equiv0$ and $\eta\equiv0$.
For $\sigma>0$, every nontrivial solution satisfies
\[
    \int_{\R^2}\frac{\eta_x^2}{\sqrt{1+|\nabla\eta|^2}}\dxi
    >
    \int_{\R^2}\frac{\eta_y^2}{\sqrt{1+|\nabla\eta|^2}}\dxi.
\]
\end{theorem}

The proof does not assume that $\eta$ has a fixed sign or that its amplitude is small. It is straightforward to verify that the integrability assumptions are satisfied whenever a quantitative decay rate
\[
    |\eta(\xi)|+ \ |\nabla \eta(\xi)| = O\left(1/(1+|\xi|^{1+\epsilon})\right)
\]
is satisfied for some $\epsilon > 0$ as $|\xi| \to \infty$.

Besides the proof based on integral identities, we also present a formal variational approach that might also be of interest. It is based on the energy–momentum functional associated with traveling-wave solutions of the Euler equations. Using an anisotropic scaling of the horizontal variables, combined with a rescaling of the velocity potential, we formally derive the integral identity used in the proof of the theorem. We outline this argument in Section \ref{sec:var}.

Our proof of Theorem~\ref{prop:main} is based on the kinetic energy identity in Proposition~\ref{integral_id1}
\[
    \int_{\Om} |\nabla \phi|^2 \dV = c \int_{\R^2} \eta \psi_x \dxi,
\]
and the anisotropic identity in Proposition~\ref{proposition_id2}
\[
    \int_{\Om}(\phi_x^2-\phi_y^2)\dV
    =c\int_{\R^2}\eta\psi_x\dxi
    -\sigma\int_{\R^2}\frac{\eta_x^2-\eta_y^2}{\sqrt{1+|\nabla\eta|^2}}\dxi.
\]
Here $\psi=\phi|_S$ is the restriction of the velocity potential to the surface. Subtracting these identities gives the stated balance between the transverse and vertical kinetic energy components and the weighted slope difference. For $\sigma=0$, the balance forces $\phi_y$ and $\phi_z$ to vanish.

The main technical difficulty in the proof of Theorem~\ref{prop:main} arises from cut-off function arguments. The anisotropic identity follows from a vector Rellich-type formula.

Finally, we consider the infinite depth case, where the fluid domain $ \Om = \{(\xi,z):-\infty<z<\eta(\xi)\}$ is unbounded in the negative $z$-direction. In this case we need to replace the bottom kinematic condition \eqref{eq:bottom} by the assumption $\phi \in H^1(\Omega)$.
 
\begin{theorem}\label{prop:maininfinite}
Let $\sigma \geq 0$ be given. Suppose $\eta\in C^2(\R^2)$ and $\phi\in C^2(\overline\Om)$ are real-valued
classical solutions of the infinite-depth problem \eqref{eq:laplace}, \eqref{eq:kinematic} and \eqref{eq:bernoulli}. Assume
\begin{align}
 &\eta\in H^1(\R^2)\cap W^{1,\infty}(\R^2),
       \label{eq:surface-hyp-infinite}\\
 &\phi\in L^\infty(\Om) \cap H^1(\Om).
       \label{eq:potential-hyp-infinite}
\end{align}
Then 
\[
    \int_{\Om} (2 \phi_y^2 + \phi_z^2 )\dV = \sigma \int_{\R^2} \frac{\eta_x^2 - \eta_y^2}{\sqrt{1+|\nabla \eta|^2}} \dxi.
\]
\end{theorem}

In particular, for $\sigma = 0$ no nontrivial localized solutions exist in the infinite depth case. The proof of the theorem follows exactly the same line, except we do not need to prove the integrability of $|\nabla \phi|^2$ as it appears as one of the assumptions. Thus, Lemmas 1 and 2 can be omitted. As for the rest of the argument, we follow the same line. The only exception is that the cut-off functions have to be defined within the three-dimensional space in order to avoid integration at infinity as $z \to -\infty$. For simplicity of exposition, we omit these technical details, since the proof is almost identical.

\section{Proof of Theorem \ref{prop:main}}\label{proof_thm1}

We begin with three lemmas that provide estimates in the fluid domain and
on its boundary. The two propositions that follow establish the kinetic
energy identity and the anisotropic identity, which we combine to prove
the theorem.

\begin{lemma}\label{lem:energy-lifting}
Under the hypotheses of Theorem \ref{prop:main}, we have
\begin{equation}
 \int_{\Omega} |\nabla \phi|^2 \dV
 \le\frac{c^2}{d_0}
       \left(\norm\eta_2^2+\frac{h^2}{3}\norm{\eta_x}_2^2\right).
 \label{eq:energy-lifting-bound}
\end{equation}
In particular, this estimate does not assume finite kinetic energy. 
\end{lemma}
The exact constant on the right-hand side of \eqref{eq:energy-lifting-bound} is not essential for the later proof of the theorem. We only need to know that the corresponding norm of $\nabla \phi$ is finite.

\begin{proof}
Let
\begin{equation}
 \boldsymbol{B}(\xi,z)=\left(\frac{\eta}{\eta+h},\ 0,\,
                    -\frac{h(z+h)\eta_x}{(\eta+h)^2}\right).
 \label{eq:kinematic-lifting}
\end{equation}
We record that $\diver \boldsymbol{B}=0$ and that its normal component
vanishes on the bottom. On the free surface, we have
\[
 \boldsymbol{B}|_S\cdot \N=-\eta_x,
\]
where $\bfN=(-\eta_x,-\eta_y,1)$. 
After integrating, we find
\begin{align}
 \norm {\boldsymbol{B}}_{L^2(\Om)}^2
 &\leq \int_{\R^2}\frac{\eta^2+\frac{h^2}{3}\eta_x^2}{d_0}\dxi<\infty.
 \label{eq:lifting-norm}
\end{align}
Let us now consider the divergence-free vector field 
\[
\boldsymbol{W}:=\grad\phi-c\boldsymbol{B},
\]
which has zero normal component on both boundaries by \eqref{eq:bottom}, \eqref{eq:kinematic}. In what follows, we will need to use cut-off functions with arbitrarily small norms of the gradient. For this purpose, we set
\begin{equation}
 \rho_R(\xi)=
 \begin{cases}
  1,&\abs\xi\le R,\\[1mm]
  \dfrac{\log(R^2/\abs\xi)}{\log R},&R<\abs\xi<R^2,\\[2mm]
  0,&\abs\xi\ge R^2.
 \end{cases}
 \label{eq:log-cutoff}
\end{equation}
Since $\rho_R$ is Lipschitz and compactly supported, we may use it
in the integration by parts below. Since the fluid depth is uniformly bounded, we find
\begin{equation}
 \int_\Om\abs{\grad\rho_R}^2\dV
 \le\frac{2\pi \|h+\eta\|_\infty}{(\log R)^2}\int_R^{R^2}\frac{\dd r}{r}
 =\frac{2\pi \|h+\eta\|_\infty}{\log R}\longrightarrow0.
 \label{eq:log-cutoff-energy}
\end{equation}
Now we apply the divergence theorem to $\rho_R^2 \phi \boldsymbol{W}$ and obtain
\begin{align}
 \int_\Om\rho_R^2\abs{\grad\phi}^2\dV
 &=c\int_\Om\rho_R^2 \boldsymbol{B}\cdot\grad\phi\dV\notag\\
 &\quad-2\int_\Om\rho_R\phi
                 (\grad\phi-c\boldsymbol{B})\cdot\grad\rho_R\dV.
 \label{eq:lifting-cutoff-identity}
\end{align}
There are no boundary terms because $\boldsymbol{W}\cdot\mathbf{n}=0$
on $\partial\Omega$. We estimate the first integral in \eqref{eq:lifting-cutoff-identity} as
\[
c\int_\Om\rho_R^2 \boldsymbol{B}\cdot\grad\phi\dV \leq \tfrac12 \int_\Om\rho_R^2\abs{\grad\phi}^2\dV + \tfrac12 c^2\int_\Om|\boldsymbol{B}|^2\dV.
\]
As for the second integral, given small $\epsilon>0$, we bound it in absolute value by
\[
\epsilon \int_\Om\rho_R^2\abs{\grad\phi}^2\dV + \epsilon \int_\Om|\boldsymbol{B}|^2\dV + C_\epsilon \int_\Om|\grad\rho_R|^2\dV.
\]
Here we used the fact that $\rho_R$ and $\phi$ are bounded.
For each fixed $\epsilon>0$, the last term tends to zero as
$R\to\infty$ by \eqref{eq:log-cutoff-energy}. Absorbing the terms
involving $\rho_R^2|\nabla\phi|^2$ into the left-hand side and letting
first $R\to\infty$ and then $\epsilon\to0$, we obtain
\[
 \norm{\nabla\phi}_{L^2(\Om)}^2
 \leq c^2\norm{\boldsymbol{B}}_{L^2(\Om)}^2.
\]
The desired estimate then follows from \eqref{eq:lifting-norm}.
\end{proof}

\begin{lemma}\label{lem:bottom}
Under the hypotheses of Theorem~\ref{prop:main},
\begin{equation}
 \int_{\R^2}|(\nabla \phi)|_B|^2\dxi < +\infty.
 \label{eq:bottom-trace}
\end{equation}
\end{lemma}

\begin{proof}
The entire strip $-h<z<-h+d_0$ lies in $\Om$. Reflect $\phi$ evenly across
$z=-h$ to obtain a harmonic function $\widetilde\phi$ on
$\R^2\times(-h-d_0,-h+d_0)$. Then $\abs{\grad\widetilde\phi}^2$ is subharmonic and even in $z+h$. Choose $r=d_0/2$. The mean-value inequality at $(\xi,-h)$ gives
\[
  \abs{\left.\grad\widetilde\phi\right|_B}^2\le\frac{3}{4\pi r^3}
 \int_{B_r((\xi,-h))}\abs{\grad\widetilde\phi}^2\dV.
\]
After integration in $\xi$ we conclude
\begin{align*}
 \int_{\R^2}\abs{\left.\grad\phi\right|_B}^2\, \dxi 
 &\le \frac{3}{d_0} \int_{\Om} |\nabla \phi|^2 \dV < +\infty.
\end{align*}
The latter integral is finite by Lemma \ref{lem:energy-lifting}.
\end{proof}
For the next results we will have need of the following cutoff function.
Let $\chi\colon[0,\infty)\to[0,1]$ be a smooth, nonincreasing cutoff function such that
$\chi(x)=1$ for all $x\in[0,1]$, $\chi(x)=0$ on $[2,\infty)$, and
$0\leq\chi(x)\leq1$ on $(1,2)$.
For every $R>0$, let
\begin{equation*}
    \chi_R(\xi)=\chi\left(\frac{|\xi|}{R}\right),
\end{equation*}
and let
\begin{align*}
    B_R&=\{\xi\in\RR^2:|\xi|<R\},\\
    A_R&=B_{2R}\setminus\overline{B_R},\\
    A_{\Omega,R}&=\{(\xi,z)\in\Omega:\xi\in A_R\}.
\end{align*}
We have
\begin{equation*}
    \supp(\chi_R)\subseteq B_{2R},
    \qquad
    \supp(\nabla_\xi\chi_R)\subseteq A_R,
\end{equation*}
and
\begin{equation*}
    |\nabla_\xi\chi_R|
    \leq\frac{C_\chi}{R},
\end{equation*}
for some constant $C_\chi>0$.
With this in place, we proceed to prove the following lemma.

\begin{lemma}
Under the hypotheses of Theorem~\ref{prop:main}, the following statements hold:
\begin{enumerate}[label=(\roman*)]
    \item $\displaystyle\int_{\RR^2}
        \left.|\nabla\phi|^2\right|_{S}\,\dd\xi<\infty$,
    \item $\displaystyle\int_{\RR^2}|\nabla_\xi\psi|^2\, \dd \xi<\infty$.
\end{enumerate}
\end{lemma}

\begin{proof}
Let $w=\phi_z$ and
\begin{equation*}
    \bfT=w\nabla\phi-\frac12|\nabla\phi|^2\bfe_z.
\end{equation*}
Then, using equation \eqref{eq:laplace}, we find that
\begin{align*}
    \nabla\cdot \bfT
    &=\nabla w\cdot\nabla\phi+w\Delta\phi
      -\frac12\partial_z\bigl(|\nabla\phi|^2\bigr)\\
    &=\partial_z\nabla\phi\cdot\nabla\phi
      -\partial_z\nabla\phi\cdot\nabla\phi\\
    &=0.
\end{align*}
Moreover,
\begin{align*}
    \left.\bfT\right|_{S}\cdot\bfN
    &=\left.\left(w\nabla\phi-\frac12|\nabla\phi|^2\bfe_z\right)
      \right|_{S}\cdot\bfN\\
    &=\left.w\nabla\phi\right|_{S}\cdot\bfN
      -\frac12\left.|\nabla\phi|^2\right|_{S}\\
    &=-c\left.w\right|_{S}\eta_x
      -\frac12\left.|\nabla\phi|^2\right|_{S},
\end{align*}
where we used equation \eqref{eq:kinematic}. Furthermore, by using equation \eqref{eq:bottom}, we find that
\begin{align*}
    \left.\bfT\right|_{B}\cdot(-\bfe_z)
    &=-\left.w\phi_z\right|_{B}
      +\frac12\left.|\nabla\phi|^2\right|_{B}\\
    &=\frac12\left.|\nabla\phi|^2\right|_{B}.
\end{align*}
Next, by the divergence theorem, we find that
\begin{align*}
    \int_\Omega\nabla\chi_R\cdot\bfT\,\dd V
    &=\int_\Omega\bigl(\nabla\chi_R\cdot\bfT
      +\chi_R\underbrace{(\nabla\cdot\bfT)}_{=0}\bigr)\,\dd V\\
    &=\int_{\RR^2}\chi_R
      \left.\bfT\cdot\bfN\right|_{S}\,\dd\xi
      +\int_{\RR^2}\chi_R\bfT\vert_B\cdot(-\bfe_z)\,\dd\xi\\
    &=\int_{\RR^2}\chi_R
      \left(-c \left.w\right|_S\eta_x
      -\frac12\left.|\nabla\phi|^2\right|_S\right)\,\dd\xi\\
    &\qquad+\int_{\RR^2}\chi_R
      \left(\frac12\left.|\nabla\phi|^2\right|_{B}\right)\,\dd\xi.
\end{align*}
From this, we find that
\begin{align*}
    \int_{\RR^2}\chi_R
      \left.|\nabla\phi|^2\right|_{S}\,\dd\xi&=-2c\int_{\RR^2}\chi_R\left.w\right|_S\eta_x\,\dd\xi
      +\int_{\RR^2}\chi_R
      \left.|\nabla\phi|^2\right|_{B}\,\dd\xi
    -2\int_\Omega w\nabla\chi_R\cdot\nabla\phi\,\dd V
      ,
\end{align*}
and so
\begin{equation}\label{eq:surface-estimate}
\begin{aligned}
    \int_{\RR^2}\chi_R\left.|\nabla\phi|^2\right|_{S}\,\dd\xi
    &\leq\left|2c\int_{\RR^2}\chi_R\left.w\right|_{S}\eta_x\,\dd \xi\right|\\
    &\qquad+\int_{\RR^2}\chi_R
      \left.|\nabla\phi|^2\right|_{B}\,\dd\xi\\
    &\qquad+2\left|\int_\Omega
      w\nabla\chi_R\cdot\nabla\phi\,\dd V\right|.
\end{aligned}
\end{equation}
We proceed to estimate each integral on the right-hand side of \eqref{eq:surface-estimate}.
For the first integral, we have
\begin{equation*}
\left|2c\int_{\RR^2}\chi_Rw\vert_S\eta_x\,\dd \xi\right|
    \leq\frac12\int_{\RR^2}\chi_R
      \left.|\nabla\phi|^2\right|_{S}\,\dd\xi
      +2c^2\int_{\RR^2}\eta_x^2\,\dd\xi.
\end{equation*}
For the second integral in \eqref{eq:surface-estimate}, we simply use
\begin{equation*}
    \int_{\RR^2}\chi_R\left.|\nabla\phi|^2\right|_{B}\,\dd\xi\leq     \int_{\RR^2}\left.|\nabla\phi|^2\right|_{B}\,\dd\xi.
\end{equation*}
Finally, for the third integral in \eqref{eq:surface-estimate}, we have
\begin{align*}
    \left|2\int_\Omega w\nabla\chi_R\cdot\nabla_\xi\phi\,\dd V\right|
    &\leq2\int_\Omega|\nabla\chi_R|\,|w|\,|\nabla_\xi\phi|\,\dd V\\
    &\leq 2\int_\Omega |\nabla\chi_R|(
    |w|^2+|\nabla_\xi\phi|^2)\, \dd V\\
    &\leq\frac{2C_\chi}{R}\int_\Omega|\nabla\phi|^2\,\dd V.
\end{align*}
Using these estimates in \eqref{eq:surface-estimate}, we find that
\begin{align*}
    \frac12\int_{\RR^2}\chi_R
      \left.|\nabla\phi|^2\right|_{S}\,\dd\xi
    &\leq 2c^2\int_{\RR^2}\eta_x^2\,\dd\xi+\int_{\RR^2}\left.|\nabla\phi|^2\right|_{B}\,\dd\xi
      +\frac{2C_\chi}{R}\int_\Omega|\nabla\phi|^2\,\dd V.
\end{align*}
Letting $R\to\infty$ and applying the monotone convergence theorem, we get
\begin{equation*}
    \frac{1}{2}\int_{\RR^2}\left.|\nabla\phi|^2\right|_{S}\,\dd\xi
    \leq 2c^2\|\eta_x\|_{L^2}^2
      +\left\|\left.\nabla\phi\right|_{B}\right\|_{L^2(\RR^2)}^2
    <\infty
\end{equation*}
by Lemma \ref{lem:bottom}.
Part (ii) follows immediately from (i), since
\begin{align*}
    |\nabla_\xi\psi|
    &=\left.\left|
      (\phi_x+\eta_x\phi_z,\,\phi_y+\eta_y\phi_z)
      \right|\right|_{S}\\
    &=\left.\left|\nabla_\xi\phi+\phi_z\nabla\eta\right|\right|_{S}\\
    &\leq\bigl(1+\|\nabla\eta\|_{L^\infty}\bigr)
      \left.|\nabla\phi|\right|_{S}.
\end{align*}
Integrating the square of this inequality and using (i)
yields (ii).
\end{proof}
We now prove the following identity.
\begin{proposition}\label{integral_id1}
Under the same assumptions as in Theorem \ref{prop:main}, we have
\begin{equation*}
    \int_\Omega|\nabla\phi|^2\,\dd V
    =c\int_{\RR^2}\eta\psi_x\,\dd\xi.
\end{equation*}
\end{proposition}

\begin{proof}
Using \eqref{eq:laplace}, \eqref{eq:bottom} and \eqref{eq:kinematic}, we find that
\begin{align*}
    0&=\int_\Omega\chi_R\phi\Delta\phi\,\dd V\\
    &=-\int_\Omega\nabla(\chi_R\phi)\cdot\nabla\phi\,\dd V
      +\int_{\partial\Omega}(\bfn\cdot\nabla\phi)\chi_R\phi\,\dd S\\
    &=-\int_\Omega\chi_R|\nabla\phi|^2\,\dd V
      -\int_\Omega\phi\nabla\chi_R\cdot\nabla\phi\,\dd V\\
    &\qquad+\int_{\RR^2}\left.\bfN\cdot\nabla\phi\right|_{S}
      \chi_R\psi\,\dd\xi
      +\int_{\mathbb{R}^2}(-\bfe_z)\cdot\nabla\phi
      \chi_R\phi\big|_B\,\dd\xi\\
    &=-\int_\Omega\chi_R|\nabla\phi|^2\,\dd V
      -\int_\Omega\phi\nabla\chi_R\cdot\nabla\phi\,\dd V\\
    &\qquad-c\int_{\RR^2}\chi_R\eta_x\psi\,\dd\xi.
\end{align*}
Hence
\begin{equation*}
    \int_\Omega\chi_R|\nabla\phi|^2\,\dd V
    =-\int_\Omega\phi\nabla\chi_R\cdot\nabla\phi\,\dd V
      -c\int_{\RR^2}\chi_R\psi\eta_x\,\dd\xi.
\end{equation*}
By integrating by parts in the second integral, we get
\begin{equation}\label{aux_lemma2}
    \int_\Omega\chi_R|\nabla\phi|^2\,\dd V=-\int_\Omega\phi\nabla\chi_R\cdot\nabla\phi\,\dd V+c\int_{\RR^2}(\chi_R)_x\psi\eta\,\dd\xi
      +c\int_{\RR^2}\chi_R\psi_x\eta\,\dd\xi.
\end{equation}
We estimate the first two integrals on the right-hand side of \eqref{aux_lemma2}:
\begin{align*}
    \left|\int_\Omega\phi\nabla\chi_R\cdot\nabla\phi\,\dd V\right|
    &\leq\|\phi\|_{L^\infty(\Omega)}
      \|\nabla\chi_R\|_{L^2(A_{\Omega,R})}
      \|\nabla\phi\|_{L^2(A_{\Omega,R})}\\
    &\leq C_\chi\sqrt{3\pi(h+\|\eta\|_{L^\infty(\RR^2)})}\|\phi\|_{L^\infty(\Omega)}
      \|\nabla\phi\|_{L^2(A_{\Omega,R})}\rightarrow0,\\
    \left|\int_{\RR^2}(\chi_R)_x\psi\eta\,\dd\xi\right|
    &\leq\|\psi\|_{L^\infty(\RR^2)}
      \|(\chi_R)_x\|_{L^2(A_R)}
      \|\eta\|_{L^2(A_R)}\\
    &\leq C_\chi\sqrt{3\pi}\|\psi\|_{L^\infty(\RR^2)}
      \|\eta\|_{L^2(A_R)}\rightarrow0
\end{align*}
as $R\rightarrow\infty$. Here we used that $|A_R|=3\pi R^2$ and $|A_{\Omega,R}|\leq 3\pi R^2(h+\|\eta\|_{L^\infty(\RR^2)})$. 
The limits follow from the fact that $\nabla\phi\in L^2(\Omega)$ and $\eta\in L^2(\RR^2)$.
\end{proof}
We now turn to the anisotropic integral identity, which is a key component of
the nonexistence proof.
\begin{proposition}\label{proposition_id2}
Under the same assumptions as in Theorem~\ref{prop:main}, we have that
\begin{equation*}
    \int_\Omega(\phi_x^2-\phi_y^2)\,\dd V
    =c\int_{\RR^2}\psi_x\eta\,\dd\xi - \sigma \int_{\R^2} \frac{\eta_x^2 - \eta_y^2}{\sqrt{1+|\nabla \eta|^2}} \dxi.
\end{equation*}
\end{proposition}

\begin{proof}
In order to prove this identity, we introduce the auxiliary vector field
\begin{equation*}
    \bfU=(\bfV\cdot\nabla\phi)\nabla\phi
    -\frac12|\nabla\phi|^2\bfV,
\end{equation*}
where $\bfV=(x,-y,0)$. We first record that
\begin{align}
    \nabla\cdot\bfU
    &=\nabla(\bfV\cdot\nabla\phi)\cdot\nabla\phi
      +(\bfV\cdot\nabla\phi)\Delta\phi-\frac12\nabla\bigl(|\nabla\phi|^2\bigr)\cdot\bfV
      -\frac12|\nabla\phi|^2\nabla\cdot\bfV\nonumber \\
      &=\nabla(\bfV\cdot\nabla\phi)\cdot\nabla\phi-\frac12\nabla\bigl(|\nabla\phi|^2\bigr)\cdot\bfV,\label{aux_div_formula}
\end{align}
where we used \eqref{eq:laplace} and the fact that $\nabla\cdot\bfV=0$. Since
\begin{align*}
    \nabla(\bfV\cdot\nabla\phi)
    &=(\bfV\cdot\nabla)\nabla\phi
      +(\nabla\phi\cdot\nabla)\bfV\\
    &\qquad+\bfV\times\underbrace{(\nabla\times\nabla\phi)}_{=0}
      +\nabla\phi\times\underbrace{(\nabla\times\bfV)}_{=0}\\
    &=(x\partial_x-y\partial_y)\nabla\phi+(\phi_x,-\phi_y,0),\\
    \nabla\bigl(|\nabla\phi|^2\bigr)
    &=2(\nabla\phi\cdot\nabla)\nabla\phi,
\end{align*}
we obtain from equation \eqref{aux_div_formula} that
\begin{align}
    \nabla\cdot\bfU
    &=\bigl((x\partial_x-y\partial_y)\nabla\phi\bigr)\cdot\nabla\phi
      +\phi_x^2-\phi_y^2-\bigl((\nabla\phi\cdot\nabla)\nabla\phi\bigr)\cdot\bfV\nonumber\\
      &=\phi_x^2-\phi_y^2\label{div_formula},
\end{align}
where we used the fact that 
\begin{align*}
    \bigl((x\partial_x-y\partial_y)\nabla\phi\bigr)\cdot\nabla\phi
      -\bigl((\nabla\phi\cdot\nabla)\nabla\phi\bigr)\cdot\bfV=0.
\end{align*}
Next, write
\[
    \kappa=\diver\left(\frac{\nabla\eta}{\sqrt{1+|\nabla\eta|^2}}\right).
\]
At the free surface, \eqref{eq:kinematic} and \eqref{eq:bernoulli} give
\begin{align*}
    \bfU\cdot\bfN
    &=\left.
      \left((\bfV\cdot\nabla\phi)\nabla\phi\cdot\bfN
      -\frac12|\nabla\phi|^2\bfV\cdot\bfN\right)\right|_S\\
    &=\left.
      \left((\bfV\cdot\nabla\phi)(-c\eta_x)
      +\frac12|\nabla\phi|^2\bfV\cdot\nabla\eta\right)\right|_S\\
    &=\left.
      \left(-c\eta_x(x\phi_x-y\phi_y)
      +\frac12|\nabla\phi|^2(x\eta_x-y\eta_y)\right)\right|_S\\
    &=\left.
      \left(-c\eta_x(x\phi_x-y\phi_y)
      +(c\phi_x-g\eta+\sigma\kappa)(x\eta_x-y\eta_y)\right)\right|_S\\
    &=cy(\eta_x\psi_y-\eta_y\psi_x)
      -\frac g2\bfV\cdot\nabla(\eta^2)
      +\sigma\kappa\,\bfV\cdot\nabla\eta.
\end{align*}
At the bottom
\begin{equation*}
    \left.\bfU\cdot(-\bfe_z)\right|_B
    =-\left.(\bfV\cdot\nabla\phi)\phi_z\right|_B=0,
\end{equation*}
by \eqref{eq:bottom}.
From the divergence theorem we have that
\begin{equation}\label{div_thm_id}
    \int_\Omega\nabla\cdot(\chi_R\bfU)\,\dd V
    =\int_{\partial\Omega}\chi_R\bfU\cdot\bfn\,\dd S,
\end{equation}
and
\begin{align*}
    \int_\Omega\nabla\cdot(\chi_R\bfU)\,\dd V&=\int_\Omega\bigl(\nabla\chi_R\cdot\bfU
      +\chi_R(\nabla\cdot\bfU)\bigr)\,\dd V\\
      &=\int_\Omega\bigl(\nabla\chi_R\cdot\bfU
      +\chi_R(\phi_x^2-\phi_y^2)\bigr)\,\dd V,\\
    \int_{\partial\Omega}\chi_R\bfU\cdot\bfn\,\dd S&=\int_{\RR^2}\chi_R\left.\bfU\cdot\bfN\right|_S\,\dd\xi\\
    &=c\int_{\RR^2}\chi_Ry(\eta_x\psi_y-\eta_y\psi_x)\,\dd\xi
      -\frac{g}{2}\int_{\RR^2}\chi_R\bfV\cdot\nabla(\eta^2)\,\dd\xi\\
    &\quad+\sigma\int_{\RR^2}\chi_R\kappa\,\bfV\cdot\nabla\eta\dxi,
\end{align*}
so equation \eqref{div_thm_id} is equivalent to
\begin{equation}\label{anisotropic_aux}
\begin{aligned}
    \int_\Omega\chi_R(\phi_x^2-\phi_y^2)\,\dd V
    &=c\int_{\RR^2}\chi_Ry(\eta_x\psi_y-\eta_y\psi_x)\,\dd\xi\\
    &\quad-\frac{g}{2}\int_{\RR^2}\chi_R\bfV\cdot\nabla(\eta^2)\,\dd\xi
      -\int_\Omega\left(\nabla\chi_R\cdot\bfU\right)\,\dd V\\
    &\quad+\sigma\int_{\RR^2}\chi_R\kappa\,\bfV\cdot\nabla\eta\dxi.
\end{aligned}
\end{equation}
We record that
\begin{align*}
    \int_{\RR^2}\chi_Ry(\eta_x\psi_y-\eta_y\psi_x)\,\dd\xi
    &=\int_{\RR^2}\chi_Ry\eta_x\psi_y\,\dd\xi
      -\int_{\RR^2}\chi_Ry\eta_y\psi_x\,\dd\xi\\
    &=-\int_{\RR^2}y\eta\,\partial_x(\chi_R\psi_y)\,\dd\xi
      +\int_{\RR^2}\eta\,\partial_y(\chi_Ry\psi_x)\,\dd\xi\\
    &=-\int_{\RR^2}y\eta
      \bigl((\chi_R)_x\psi_y+\chi_R\psi_{xy}\bigr)\,\dd\xi\\
    &\qquad+\int_{\RR^2}\eta
      \bigl((\chi_R)_y y\psi_x+\chi_R(\psi_x+y\psi_{xy})\bigr)\,\dd\xi\\
    &=\int_{\RR^2}\chi_R\eta\psi_x\,\dd\xi
      +\int_{\RR^2}y\eta
      \bigl((\chi_R)_y\psi_x-(\chi_R)_x\psi_y\bigr)\,\dd\xi,
\end{align*}
and
\begin{align*}
    -\int_{\RR^2}\chi_R\bfV\cdot\nabla(\eta^2)\,\dd\xi
    &=\int_{\RR^2}
      \bigl(\nabla\chi_R\cdot\bfV+\chi_R(\nabla\cdot\bfV)\bigr)
      \eta^2\,\dd\xi\\
    &=\int_{\RR^2}(\nabla\chi_R\cdot\bfV)\eta^2\,\dd\xi.
\end{align*}
For the curvature term, we first record that
\[
    \frac{\nabla\eta\cdot\nabla(\bfV\cdot\nabla\eta)}
         {\sqrt{1+|\nabla\eta|^2}}
    =\frac{\eta_x^2-\eta_y^2}{\sqrt{1+|\nabla\eta|^2}}
     +\bfV\cdot\nabla\bigl(\sqrt{1+|\nabla\eta|^2}-1\bigr).
\]
Integration by parts then gives
\begin{align*}
    \int_{\RR^2}\chi_R\kappa\,\bfV\cdot\nabla\eta\dxi
    &=-\int_{\RR^2}
       \frac{\nabla\eta\cdot\nabla(\chi_R\,\bfV\cdot\nabla\eta)}
            {\sqrt{1+|\nabla\eta|^2}}\dxi\\
    &=-\int_{\RR^2}\chi_R
       \frac{\nabla\eta\cdot\nabla(\bfV\cdot\nabla\eta)}
            {\sqrt{1+|\nabla\eta|^2}}\dxi\\
    &\quad-\int_{\RR^2}
       \frac{(\bfV\cdot\nabla\eta)(\nabla\chi_R\cdot\nabla\eta)}
            {\sqrt{1+|\nabla\eta|^2}}\dxi\\
    &=-\int_{\RR^2}\chi_R
       \frac{\eta_x^2-\eta_y^2}{\sqrt{1+|\nabla\eta|^2}}\dxi\\
    &\quad+\int_{\RR^2}(\bfV\cdot\nabla\chi_R)
       \bigl(\sqrt{1+|\nabla\eta|^2}-1\bigr)\dxi\\
    &\quad-\int_{\RR^2}
       \frac{(\bfV\cdot\nabla\eta)(\nabla\chi_R\cdot\nabla\eta)}
            {\sqrt{1+|\nabla\eta|^2}}\dxi.
\end{align*}

Inserting these identities into \eqref{anisotropic_aux} yields
\begin{align}
    \int_\Omega\chi_R(\phi_x^2-\phi_y^2)\,\dd V
    &=c\int_{\RR^2}\chi_R\eta\psi_x\dxi
      -\sigma\int_{\RR^2}\chi_R
       \frac{\eta_x^2-\eta_y^2}{\sqrt{1+|\nabla\eta|^2}}\dxi\notag\\
    &\quad+c\int_{\RR^2}y\eta
      \bigl((\chi_R)_y\psi_x-(\chi_R)_x\psi_y\bigr)\,\dd\xi\nonumber\\
      &\quad +\frac g2\int_{\RR^2}(\nabla\chi_R\cdot\bfV)\eta^2\,\dd\xi
      -\int_\Omega\nabla\chi_R\cdot\bfU\dV\notag\\
    &\quad+\sigma\int_{\RR^2}(\bfV\cdot\nabla\chi_R)
       \bigl(\sqrt{1+|\nabla\eta|^2}-1\bigr)\dxi\notag\\
    &\quad-\sigma\int_{\RR^2}
       \frac{(\bfV\cdot\nabla\eta)(\nabla\chi_R\cdot\nabla\eta)}
            {\sqrt{1+|\nabla\eta|^2}}\dxi .\label{anisotropic_aux2}
\end{align}
We proceed to show that the five terms containing derivatives of $\chi_R$ in
\eqref{anisotropic_aux2} tend to $0$ as $R\to\infty$.
\begin{align*}
    \left|\int_{\RR^2}y\eta
      \bigl((\chi_R)_y\psi_x-(\chi_R)_x\psi_y\bigr)\,\dd\xi\right|
    &\leq2R\frac{C_\chi}{R}
      \|\eta\|_{L^2(A_R)}\|\nabla\psi\|_{L^2(A_R)}\\
    &=2C_\chi\|\eta\|_{L^2(A_R)}\|\nabla\psi\|_{L^2(A_R)}
      \longrightarrow0
      \quad\text{as }R\to\infty,
\end{align*}
\begin{align*}
    \left|\int_{\RR^2}(\nabla\chi_R\cdot\bfV)\eta^2\,\dd\xi\right|
    &\leq\frac{C_\chi}{R}\,4R\|\eta\|_{L^2(A_R)}^2\\
    &=4C_\chi\|\eta\|_{L^2(A_R)}^2
      \longrightarrow0
      \quad\text{as }R\to\infty,
\end{align*}
and
\begin{align*}
    \left|\int_\Omega\nabla\chi_R\cdot\bfU\,\dd V\right|
    &\leq\int_\Omega|\nabla\chi_R|\,|\bfU|\,\dd V\\
    &\leq\int_\Omega|\nabla\chi_R|
      \left(|\bfV|\,|\nabla\phi|^2
      +\frac12|\bfV|\,|\nabla\phi|^2\right)\,\dd V\\
    &\leq\frac32\frac{C_\chi}{R}\,\sqrt{8}R
      \|\nabla\phi\|_{L^2(A_{\Omega,R})}^2\\
    &=3\sqrt{2}C_\chi\|\nabla\phi\|_{L^2(A_{\Omega,R})}^2
      \longrightarrow0
      \quad\text{as }R\to\infty.
\end{align*}
For the last two terms of \eqref{anisotropic_aux2}, use $|\bfV|\leq 2R$
on $A_R$ and $\sqrt{1+|\nabla\eta|^2}-1\leq\tfrac12|\nabla\eta|^2$ to obtain
\begin{align*}
    \left|\sigma\int_{\RR^2}(\bfV\cdot\nabla\chi_R)
       \bigl(\sqrt{1+|\nabla\eta|^2}-1\bigr)\dxi\right|
    &\leq \sigma C_\chi\int_{A_R}|\nabla\eta|^2\dxi,\\
    \left|\sigma\int_{\RR^2}
       \frac{(\bfV\cdot\nabla\eta)(\nabla\chi_R\cdot\nabla\eta)}
            {\sqrt{1+|\nabla\eta|^2}}\dxi\right|
    &\leq 2\sigma C_\chi\int_{A_R}|\nabla\eta|^2\dxi .
\end{align*}
Both bounds tend to zero because $\nabla\eta\in L^2(\RR^2)$.
Letting $R\to\infty$ in \eqref{anisotropic_aux2} and applying
dominated convergence to the terms without derivatives of $\chi_R$, we obtain
\begin{equation*}
    \int_\Omega(\phi_x^2-\phi_y^2)\,\dd V
    =c\int_{\RR^2}\psi_x\eta\dxi
     -\sigma\int_{\RR^2}\frac{\eta_x^2-\eta_y^2}{\sqrt{1+|\nabla\eta|^2}}\dxi.
\end{equation*}
\end{proof}
We now conclude the proof of Theorem~\ref{prop:main}. Subtracting the
identity in Proposition~\ref{proposition_id2} from that in
Proposition~\ref{integral_id1} gives
\begin{equation}\label{zero_integral}
    \int_\Omega(2\phi_y^2+\phi_z^2)\dV
    =\sigma\int_{\RR^2}\frac{\eta_x^2-\eta_y^2}{\sqrt{1+|\nabla\eta|^2}}\dxi.
\end{equation}
If $\sigma=0$, or if $\sigma>0$ and the integral on the right-hand side
vanishes, then $\phi_y=\phi_z=0$ throughout $\Omega$, since the integrand
on the left is nonnegative and continuous.
The plane $z=-h+d_0/2$ lies in $\Omega$. Since $\phi_z=0$, the restriction
to that plane determines $\phi$ on every vertical fluid segment.
On the plane $\phi_y=0$ and, by \eqref{eq:laplace}, $\phi_{xx}=0$, so
$\phi=ax+b$ throughout $\Omega$. Since $\nabla\phi\in L^2(\Omega)$ and
the depth is bounded below by $d_0$, we have $a=0$ and $\nabla\phi=0$.

Equation \eqref{eq:bernoulli} now reads $g\eta-\sigma\kappa=0$. Testing
against $\chi_R\eta$ and integrating by parts gives
\[
    g\int_{\RR^2}\chi_R\eta^2\dxi
    +\sigma\int_{\RR^2}\chi_R\frac{|\nabla\eta|^2}{\sqrt{1+|\nabla\eta|^2}}\dxi
    =-\sigma\int_{\RR^2}
     \frac{\eta\,\nabla\chi_R\cdot\nabla\eta}{\sqrt{1+|\nabla\eta|^2}}\dxi.
\]
The right-hand side is bounded in absolute value by
$\sigma C_\chi R^{-1}\|\eta\|_{L^2(A_R)}\|\nabla\eta\|_{L^2(A_R)}$ and tends
to zero. Taking the limit gives
\[
    g\int_{\RR^2}\eta^2\dxi
    +\sigma\int_{\RR^2}\frac{|\nabla\eta|^2}{\sqrt{1+|\nabla\eta|^2}}\dxi=0.
\]
Since $g>0$ and $\sigma\geq0$, it follows that $\eta=0$.
For $\sigma>0$, the integral on the right-hand side of
\eqref{zero_integral} is nonnegative, since the left-hand side is
nonnegative. The preceding argument shows that this integral can vanish
only if $\eta=0$ and $\nabla\phi=0$. It is therefore strictly positive
for every nontrivial solution and so
\[
    \int_{\R^2}\frac{\eta_x^2}{\sqrt{1+|\nabla\eta|^2}}\dxi
    >
    \int_{\R^2}\frac{\eta_y^2}{\sqrt{1+|\nabla\eta|^2}}\dxi.
\]
This concludes the proof of Theorem \ref{prop:main}.

\section{Variational approach}\label{sec:var}
We give here a formal proof of the nonexistence of three-dimensional solitary waves in the absence of surface tension, using a variational approach to derive the $\sigma=0$ case of \eqref{zero_integral} directly. Let
\begin{equation*}
    \mathcal E(\eta,\phi)
    =\frac12\int_{\Omega_\eta}|\nabla\phi|^2\,\dd V
    +\frac g2\int_{\RR^2}\eta^2\,\dd\xi
    -c\int_{\RR^2}\eta\psi_x\,\dd\xi.
\end{equation*}
By Luke's variational principle, solutions of \eqref{eq:laplace}--\eqref{eq:bernoulli} with $\sigma=0$ are critical points of $\mathcal{E}$. For such a solution $(\eta,\phi)$ and for $\lambda>0$, define
\begin{align*}
    \eta_\lambda(x,y)&=\eta\left(\frac{x}{\lambda},\lambda y\right),\\
    \phi_\lambda(x,y,z)&=\lambda\phi\left(\frac{x}{\lambda},\lambda y,z\right),\\
    \psi_\lambda(x,y)&=\lambda\psi\left(\frac{x}{\lambda},\lambda y\right).
\end{align*}
This scaling has the property of preserving $\frac{g}{2}\int_{\mathbb{R}^2}\eta^2\ \dd\xi$ and $-c\int_{\mathbb{R}^2}\eta\psi_x\, \dd\xi$, so that any dependence of $\mathcal E(\eta_\lambda,\phi_\lambda)$
on $\lambda$ comes entirely from $\frac12\int_{\Omega}|\nabla\phi|^2\,\dd V$. Indeed, since the Jacobian corresponding to this change of variables is equal to $1$, we find that
\begin{align*}
\int_{\Omega_{\eta_\lambda}}|\nabla\phi_\lambda|^2\, \mathrm{d}V&=\int_{\Omega_\eta}(\phi_x^2+\lambda^4\phi_y^2+\lambda^2\phi_z^2)\, \dd V,\\
\int_{\mathbb{R}^2}\eta_\lambda^2\, \dd\xi&=\int_{\mathbb{R}^2}\eta^2\, \mathrm{d}\xi,\\
\int_{\mathbb{R}^2}\eta_\lambda(\psi_\lambda)_x\, \dd\xi&=\int_{\mathbb{R}^2}\eta\psi_x\, \dd\xi.
\end{align*}
We therefore have that 
\begin{equation*}
\mathcal{E}(\eta_\lambda,\phi_\lambda)=\frac{1}{2}\int_{\Omega_\eta}(\phi_x^2+\lambda^4\phi_y^2+\lambda^2\phi_z^2)\, \dd V+\frac{g}{2}\int_{\mathbb{R}^2}\eta^2\, \dd\xi-c\int_{\mathbb{R}^2}\eta\psi_x\, \dd\xi. 
\end{equation*}
Since $(\eta,\phi)$ is assumed to be a critical point of $\mathcal{E}$, we formally have that 
\begin{equation}\label{diffE}
    \frac{\dd}{\dd\lambda}\mathcal{E}(\eta_\lambda,\phi_\lambda)\bigg\vert_{\lambda=1}=\dd\mathcal{E}[\eta,\phi]\left(\frac{\dd}{\dd\lambda}\eta_\lambda,\frac{\dd}{\dd\lambda}\phi_\lambda\right)\bigg\vert_{\lambda=1}=0.
\end{equation}
However, 
\begin{equation*}
    \frac{\dd}{\dd\lambda}\mathcal{E}(\eta_\lambda,\phi_\lambda)\bigg\vert_{\lambda=1}=\int_{\Omega_\eta}(2\phi_y^2+\phi_z^2)\, \dd V,
\end{equation*}
so \eqref{diffE} implies that 
\begin{equation*}
    \int_{\Omega_\eta}(2\phi_y^2+\phi_z^2)\, \dd V=0,
\end{equation*}
which is \eqref{zero_integral} for $\sigma=0$. Hence, from this identity, we can as before conclude that $(\eta,\phi)$ is a trivial solution of \eqref{eq:laplace}--\eqref{eq:bernoulli} with $\sigma=0$.

The above argument is formal, since we have not justified that
$\lambda\mapsto(\eta_\lambda,\phi_\lambda)$ defines a differentiable
curve in the admissible function space. Indeed,  
\begin{align*}
    \frac{\dd}{\dd\lambda}\eta_\lambda\bigg|_{\lambda=1}
    &=-x\eta_x+y\eta_y,\\
    \frac{\dd}{\dd\lambda}\phi_\lambda\bigg|_{\lambda=1}
    &=\phi-x\phi_x+y\phi_y,
\end{align*}
and these terms are not directly controlled by the assumptions in Theorem \ref{prop:main}. The argument can be made rigorous by localizing using a smooth cutoff function and passing to the limit, as in Section \ref{proof_thm1}, but we omit the details here.

\section*{Acknowledgement}

The authors acknowledge the use of AI tools in this project. The authors take full responsibility for the mathematical results, arguments and final content of this paper.

\end{document}